\documentclass[12pt,a4paper]{amsart}

\usepackage[utf8]{inputenc}
\usepackage[T1]{fontenc}
\usepackage{lmodern}
\usepackage[
  left=3.2cm,
  right=3.2cm,
  top=3.0cm,
  bottom=3.2cm
]{geometry}
\usepackage{amsmath,amssymb,amsthm,mathtools}
\usepackage{xcolor,enumitem,setspace,microtype}
\usepackage{enumitem}
\providecommand{\enrico}[1]{{\color{blue}\ifhmode\enspace\fi#1}}
\usepackage[
  colorlinks=true,
  linkcolor=blue!45!black,
  citecolor=blue!45!black,
  urlcolor=blue!45!black
]{hyperref}
\usepackage{orcidlink}

\hypersetup{
  pdftitle={Interior Lipschitz estimates for a class of degenerate elliptic equations},
  pdfauthor={Enrico Caneti and Fausto Ferrari}
}

\theoremstyle{plain}
\newtheorem{theorem}{Theorem}[section]
\newtheorem{lemma}[theorem]{Lemma}

\theoremstyle{remark}

\theoremstyle{definition}
\newtheorem{definition}[theorem]{Definition}

\numberwithin{equation}{section}

\newcommand{\R}{\mathbb R}
\newcommand{\Sn}{\mathbb S^n}
\newcommand{\Ma}{\mathcal M_{\mathbf a}}

\newcommand{\opnorm}[1]{\lVert#1\rVert}

\DeclareMathOperator{\Lip}{Lip}
\DeclareMathOperator{\osc}{osc}
\DeclareMathOperator{\diag}{diag}

\newcommand{\aext}{a_{\mathrm e}}
\newtheorem{corollary}[theorem]{Corollary}

\theoremstyle{plain}
\newtheorem*{mainrestatement}{Theorem~\ref{thm:main}}

\title[Interior Lipschitz estimates for degenerate elliptic equations]
{Interior Lipschitz estimates for a class of degenerate elliptic equations}
\author[Enrico Caneti]{Enrico Caneti\,\orcidlink{0009-0001-2651-6190}}
\author[Fausto Ferrari]{Fausto Ferrari\,\orcidlink{0000-0002-2419-7018}}
\date{December 7th 2026}

\newcommand{\Addresses}{{
  \bigskip
  \footnotesize
  Enrico Caneti, \textsc{Dipartimento di Matematica,
  Universit\`a di Bologna,
  Piazza di Porta S. Donato 5,
  40126 Bologna, Italy}\par\nopagebreak
  \textit{E-mail address:} {\tt enrico.caneti2@unibo.it}\\

  \medskip
  Fausto Ferrari, \textsc{Dipartimento di Matematica,
  Universit\`a di Bologna,
  Piazza di Porta S. Donato 5,
  40126 Bologna, Italy}\par\nopagebreak
  \textit{E-mail address:} {\tt fausto.ferrari@unibo.it}\\
}}

\begin{document}
\begin{abstract}
We prove a sharp criterion for interior Lipschitz regularity for viscosity solutions
of a class of possibly degenerate fully nonlinear elliptic
equations, including those governed by the truncated Laplacians.
The proof relies on the Schur complement criterion. In particular, the operators $\mathcal{M}_{{\bf a}}(X):=\sum_{i=1}^na_i\lambda_i(X)$ belong to this class if and only if ${\bf a}\in [0,\infty)^n,$ $a_1+a_n>0$.

%For weighted partial traces with constant %nonnegative weights,
%we obtain a necessary and sufficient %condition for local Lipschitz
%regularity of all viscosity solutions of the %homogeneous equation.
%The proof is based on the Schur complement %criterion to obtain simultaneous
%lower bounds for the smallest and largest eigenvalue increments
%of the same pair of semijet matrices.
\end{abstract}
\maketitle
\tableofcontents

\section{Introduction}
In this paper, we prove interior Lipschitz regularity for
viscosity solutions of partial differential equations governed
by a class of fully nonlinear elliptic operators.

This class includes the truncated Laplacians~\cite{BGI},
weighted partial traces~\cite{FV} with $a_1+a_n>0$,
and autonomous uniformly elliptic operators.
Our main contribution concerns operators that are not
uniformly elliptic.

Our original motivation comes from equations arising in
various geometric and elliptic problems; see, e.g.,
\cite{AS,CDLV,CLN,CLN2,HMW,HL,S,W}.
We are also interested in the operators $\lambda_k(X)$,
$k\in\{1,\ldots,n\}$, where $\lambda_k(X)$ denotes the
$k$th eigenvalue of the real symmetric matrix
$X\in\mathbb S^n$.
Here $\mathbb S^n$ denotes the set of real $n\times n$
symmetric matrices.
These operators appear in the theory of differential
games~\cite{BHPR} and in geometric problems~\cite{HL}. 

We introduce a toy model equation that may be useful to describe our result.
Let $\Omega\subset\R^n$ be open.
In \cite{FV}, and later in \cite{FG},  the regularity of viscosity
solutions of equations such as
\begin{equation}\label{semplice}
\lambda_1(D^2u(x))+\lambda_n(D^2u(x))=0
\end{equation} 
was studied.

The operator $\lambda_1(\cdot)+\lambda_n(\cdot)$ is not
uniformly elliptic when $n>2$, see~\cite{FV}, whereas for $n=2$
it coincides with the classical Laplace operator.

Some regularity properties of solutions to \eqref{semplice}
are embedded in \cite{CC}, even if the authors focus mainly on uniformly elliptic operators producing a well known and satisfactory regularity theory. On the other hand, in \cite{FV} and \cite{FG}   
we can find some partial results on the regularity of the viscosity solutions of equations like \eqref{semplice}. In fact, it is worth emphasizing that although every continuous viscosity
solution of \eqref{semplice} belongs to the class
$\mathcal{S}(1/(n-1),1,0)$, see \cite{CC}, in dimensions
$n\geq3$ the operator is neither uniformly elliptic nor convex nor
concave, see~\cite{FV,FG}. In \cite{FG}, using the Ishii--Lions approach,
the authors prove that viscosity solutions of \eqref{semplice} belong
to $C_{\mathrm{loc}}^{0,\frac{1}{2}}(\Omega)$. In \cite{Vitolo}, the author proves interior Lipschitz regularity
under additional assumptions on the global behavior of the solutions.

In this paper, as a particular case of our main result,
Theorem~\ref{thm:main}, we prove that viscosity solutions
of \eqref{semplice} are locally Lipschitz continuous.

In order to better explain our contribution, which extends to a larger family of operators, let us introduce carefully the following class.

Let $n\geq2$ be an integer.  
For every real matrix $X\in\Sn,$ we consider the increasingly ordered eigenvalues $\lambda_1(X)\leq\lambda_2(X)\leq\dots\leq \lambda_n(X)$ of the matrix $X$.
The operator in the toy model is an example of a weighted
partial trace operator defined as follows.

Given $\mathbf a=(a_1,\ldots,a_n)\in[0,\infty)^n$, we define
\begin{equation}\label{maindefinition}
\Ma(X):=\sum_{i=1}^n a_i\lambda_i(X),
\qquad X\in\Sn,
\end{equation}
as the weighted trace of $X$ associated with $\mathbf a$.

The weighted trace operators with $a_1+a_n>0$ belong to a larger
class, which we denote by $\mathcal{F}_{k,S}$, with
$k=a_1+a_n$ and $S=\sum_{i=1}^n a_i$, and introduce
in Section~\ref{mainproperties}. As $k$ and $S$ vary, these
classes also include all autonomous fully nonlinear
uniformly elliptic operators.

Assume $H\in C(\R^n)$ and there exists a constant $C_H\geq0$ such that
\begin{equation}\label{eq:H}
 |H(p+q)-H(p)|\leq C_H(1+|p|+|q|)|q|
 \qquad(p,q\in\R^n).
\end{equation}

Let $F\in\mathcal F_{k,S}$, $G\geq0$ a constant and let $u$ satisfy
the following inequalities in the viscosity sense:
\begin{equation}\label{eq:inequalities}
 -G\leq F(D^2u)+H(Du)\leq G,
\end{equation}
see Definition \ref{definizione_viscosa} in Section \ref{mainproperties}.

In particular, if $u$ solves
$F(D^2u)+H(Du)=f(x)$ in the viscosity sense, with
$f\in C(\Omega)\cap L^\infty(\Omega)$, \cite{CIL}, then $u$ satisfies \eqref{eq:inequalities} for $G:=\|f\|_{L^\infty (\Omega)}.$

For every $x_0\in \Omega$ and $B_R(x_0)\Subset \Omega$, let us denote $U:=\osc_{B_R(x_0)}u$ and $$\Lip(u;B_{R/2}(x_0)):=\sup_{x,y\in B_{R/2}(x_0),\:x\not=y}\frac{|u(x)-u(y)|}{|x-y|}.$$ 

We can now state our main result.

\begin{theorem}\label{thm:main}
Let $k,S$ be positive given numbers such that $0<k\leq S$.  Assume that $F\in\mathcal F_{k,S}$  and \eqref{eq:H} holds. Suppose that $u\in C(\Omega)$ satisfies \eqref{eq:inequalities} in the viscosity sense in
$B_R(x_0)\Subset\Omega$. 
Set $\aext=k/2$.
Then
\begin{equation}\label{eq:sharp}
 \Lip(u;B_{R/2}(x_0))
 \leq\frac{2048}{R}\left[
 \sqrt{\frac{U(SU+R^2G)}{\aext}}
       +\frac{C_H}{\aext}U(R+U)\right].
\end{equation}
\end{theorem}

\vspace{0.6cm}

\medskip

A crucial consequence of Theorem~\ref{thm:main} is the following
sharp criterion for interior Lipschitz regularity
for homogeneous weighted partial trace equations.
For every $\mathbf a\in[0,\infty)^n$,
\[
a_1+a_n>0
\quad \text{if and only if}\quad
u\in C_{\mathrm{loc}}^{0,1}(\Omega)
\quad\text{for all solutions of } \Ma(D^2u)=0,
\]

\vspace{0.6cm}
where the solutions are understood in the continuous viscosity
sense. See Corollary~\ref{cor:sharp-criterion} for the precise statement.

Theorem~\ref{thm:main}, for constant nonnegative weights, establishes a quantitative interior Lipschitz
estimate under the spectral condition $a_1+a_n >0$.
The intermediate weights in \eqref{maindefinition} 
may vanish, as may
either extreme weight. The result applies in every dimension $n\geq2$ and
includes the truncated Laplacians $\mathcal P_k^\pm$, see \cite{BGI21}, the operators
supported on the two extreme eigenvalues, and weighted traces that
may lack convexity, concavity and uniform ellipticity like \eqref{semplice}, see also \cite{FV} and \cite{FG}.

\medskip

For constant nonnegative weights, the condition $a_1+a_n>0$
is sharp. Indeed, as shown later in Corollary~\ref{cor:sharp-criterion},
it is necessary and sufficient for every continuous viscosity
solution of the homogeneous equation to be locally Lipschitz.
The following counterexample illustrates its necessity.

\smallskip
\noindent\emph{Counterexample.}
Let $n=3$ and consider $F(X)=\lambda_2(X)$.
This operator has weights $(0,1,0)$ and satisfies
the scalar-shift bound with $S=1$. No choice of weights in \eqref{eq:operator}
gives $\aext>0$ for this operator. With $H\equiv0$ and $G=0$, the function
\[
 u(x_1,x_2,x_3)=\sqrt{|x_1|}
\]
is a continuous viscosity solution of $\lambda_2(D^2u)=0$ in $\R^3$
and fails to be locally Lipschitz at every point of the plane $\{x_1=0\}$.
For the proof, see Appendix~\ref{app:endpoint-counterexample}.
The same counterexample also holds for any $n \ge 3$.

Our result applies to continuous viscosity solutions of the
two-sided inequalities \eqref{eq:inequalities}, with bounded
forcing and an autonomous Hamiltonian satisfying \eqref{eq:H}.
In particular, it provides, in a single argument, quantitative
interior Lipschitz estimates for both $\mathcal P_j^+$ and
$\mathcal P_j^-$, for every $1\leq j\leq n$, under a condition
that allows for noncoercive Hamiltonians.

The increment
condition imposed on $H$ includes genuinely quadratic terms such as $H(p)=p^TQp$
for any symmetric matrix $Q$. The estimate on $B_{R/2}$ uses only
data on $B_R$, and its dependence on the solution is through its
oscillation. The numerical prefactor is the same in every dimension.
In particular, the bound stays uniform as one extreme weight tends
to zero, provided the endpoint sum stays uniformly positive and the
scalar-shift bound $S$ stays bounded. If the endpoint condition is dropped, local Lipschitz regularity can fail even for $H\equiv0$ and $G=0$.

%When both extreme weights vanish,
%arbitrary continuous profiles of the form $u(x)=g(x_1)$ solve the
%homogeneous equation, as in the example above and
%\cite[Section~2.1]{FG}.

Model problems for spectral degeneracy include the convex-envelope
equation studied 
%by Oberman and Silvestre~
in \cite{OS}.
%and 
The truncated
Laplacians 
%studied by Birindelli, Galise and Ishii~
are studied in \cite{BGI,BGI21}.
Related game formulations and evolution problems appear in
\cite{BR,BER}. For equations with nonlinear gradient terms, the
literature also addresses solvability, maximum principles, Liouville
theorems and Harnack inequalities~\cite{BGR,KMT23,KMT,MP}.

%Ferrari and Vitolo~
In \cite[Theorem~5.3]{FV} the authors establish interior
H\"older estimates for weighted partial trace equations with both
extreme weights positive. 
%Ferrari and Galise~
In \cite[Theorem~1.1]{FG}  
an explicit H\"older exponent under the same Hamiltonian
increment condition used here appears.
%For 
When $H\equiv0$, in \cite{FG}
%Ferrari and Galise 
the authors identified the case in
which exactly one extreme weight is positive as an open
regularity problem \cite[Section~2.1, p.~546]{FG}.
Theorem~\ref{thm:main} gives interior Lipschitz regularity
in this case and also covers autonomous Hamiltonians
satisfying \eqref{eq:H}.
A game-theoretic approach to H\"older regularity for
related equations was developed in~\cite{BHPR}.

For a single extreme eigenvalue, in
\cite[Proposition~3.2]{BGI} the authors obtain local
Lipschitz estimates for one-sided viscosity inequalities
with Hamiltonians of linear growth that may depend on $x$.
For weighted traces with both extreme weights positive
\cite[Theorem~1.1]{Vitolo} establishes a Lipschitz
estimate in an interior cube for the Dirichlet problem
for the homogeneous equation, under geometric assumptions
on the unbounded domain and with boundary data vanishing
at infinity.

In \cite[Proposition~2.3 and Remark~2.4]{BGI26}
the authors obtain one-sided interior Lipschitz estimates
for a single extreme eigenvalue with power Hamiltonians
of at most quadratic growth.
In \cite[Proposition~2.7 and Remark~2.8]{BGI26}
they also prove interior Lipschitz estimates for solutions
with coercive power Hamiltonians of exponent $p>1$ and
Lipschitz right-hand sides, in a class of operators that
includes weighted partial traces. This result also covers
superquadratic exponents and intermediate eigenvalues.

The proof of Theorem 1.1 combines the Ishii–Lions doubling-of-variables method \cite{IL,CIL}, a penalization inspired by \cite{IS}, and the classical Schur complement \cite[Theorem~1.12(b), \S~1.4, p.~34]{HornZhang}.

At a positive doubled maximum, the theorem of
sums gives an upper block matrix inequality and, in particular,
$X\leq Y$. 
More precisely, whenever $X\leq Y$, it follows
 that all ordered eigenvalue increments
$\lambda_i(Y)-\lambda_i(X)$ are nonnegative, see Section \ref{mainproperties} for the details. A lower bound for
$\operatorname{tr}(Y-X)$ controls their sum. In a weighted trace,
the positive increments may all occur at indices with zero weight.
%Ferrari and Galise~\cite[formulas (2.13)--(2.17)]{FG} already use the
%block inequality to estimate the contribution of the extreme
%eigenvalues in their H\"older argument.

In fact, the main novelty in the proof of Theorem \ref{thm:main} arises from the classical Schur complement criterion, see e.g.
\cite[Theorem~1.12(b), \S~1.4, p.~34]{HornZhang} 
that allows us to address 
%the apparently lack of information 
the lack of structure of the operator in applying the Ishii--Lions method.

The new estimate gives a separate lower bound for each extreme
eigenvalue increment. Let $b,h>0$ and $T,X,Y\in\Sn$. If
\[
 \operatorname{diag}(X,-Y):=\begin{pmatrix}
  X & 0\\
  0 & -Y
 \end{pmatrix}
 \leq
 \begin{pmatrix}
  T & -T\\
  -T & T
 \end{pmatrix},
 \qquad
 T\leq bI,\qquad \lambda_1(T)\leq-h
\]
then Lemma~\ref{lem:gap} gives
\[
 \lambda_i(Y)-\lambda_i(X)\geq\frac{h^2}{b+h}
 \qquad\text{for }i\in\{1,n\}.
\]
Both bounds hold for the same pair of semijet matrices.
By the monotonicity of the ordered eigenvalues, the other
eigenvalue increments are nonnegative, so these bounds yield
\[
 F(Y)-F(X)\geq
 \bigl(a_1(X,Y)+a_n(X,Y)\bigr)\frac{h^2}{b+h}
 \geq k\frac{h^2}{b+h}.
\]
Combining this lower bound with the viscosity inequalities
rules out a positive maximum of the penalized function.

\medskip

The paper is organized as follows. In Section~\ref{mainproperties},
we define the class $\mathcal F_{k,S}$ and its main properties.
In Section~3, we establish the key spectral Lemma \ref{lem:gap}, on which the proof of Theorem \ref{thm:main} is based.
In Section~4, we prove Theorem \ref{thm:main} and derive the sharp
criterion for weighted partial traces, see Corollary \ref{cor:sharp-criterion}.
Appendix~\ref{app:endpoint-counterexample} is devoted to the
proof of the counterexample.

\section{Definitions and preliminary results}\label{mainproperties}

In this section we define
the class $\mathcal{F}_{k,S}$ and we give the definition
of viscosity solutions to our problem.

For $A,B\in\Sn$, we write $A\leq B$ if $B-A$
is positive semidefinite.

The Courant--Fischer min--max principle
\cite[Chapter~4, \S~4.2, Theorem~4.2.6]{HornJohnson}
implies monotonicity in the Loewner order
\begin{equation}\label{eq:cf-order}
 A\leq B\quad\mbox{implies}\quad
 \lambda_i(A)\leq\lambda_i(B),\qquad i=1,\ldots,n.
\end{equation}

\medskip

Let $\mathcal D=\{(X,Y)\in\Sn\times\Sn:\ X\leq Y,\ X\ne Y\}$ and $F:\Sn\to\R$ be a continuous operator admitting nonnegative
weights $a_i:\mathcal D\to[0,\infty)$, $i=1,\ldots,n$, such that
\begin{equation}\label{eq:operator}
 F(Y)-F(X)=\sum_{i=1}^n a_i(X,Y)\bigl(\lambda_i(Y)-\lambda_i(X)\bigr)
 \qquad ((X,Y)\in\mathcal D).
\end{equation}
Fix $0<k\leq S<\infty$. We assume that

\begin{enumerate}[label=(\roman*), ref=(\roman*)]
    \item \label{ass:lower}
    $a_1(X,Y)+a_n(X,Y)\geq k$ uniformly on $\mathcal D$.

    \item \label{ass:upper}
    $\sum_{i=1}^n a_i(X,X+tI)\leq S$ for every 
    $X\in\Sn$ and $t>0$.
\end{enumerate}

We denote by
$\mathcal F_{k,S}$ the class of operators $F$ satisfying
\eqref{eq:operator}, \ref{ass:lower} and \ref{ass:upper}.

In particular, setting $\aext=k/2$, we have $S\geq2\aext>0$ and
\begin{equation}\label{eq:identities}
 kt\leq F(X+tI)-F(X)=t\sum_{i=1}^n a_i(X,X+tI)\leq St
 \qquad(t>0).
\end{equation}

\medskip

For constant nonnegative weights $a_i(X,Y)\equiv a_i$,
$i=1,\dots,n$, we write $\mathbf a=(a_1,\ldots,a_n)$
and obtain the weighted partial trace $\mathcal{M}_{\mathbf a}$
defined in \eqref{maindefinition}.
With $k=a_1+a_n>0$ and $S=\sum_i a_i$, the operator $\Ma$
is continuous and belongs to $\mathcal{F}_{k,S}$.
Indeed, let $X,Y\in\Sn$ and set $d=\opnorm{Y-X}$,
where $\|\cdot\|$ denotes the operator norm.
By the Cauchy--Schwarz inequality, for every $v\in\R^n$,
\[
 |v^T(Y-X)v|\leq |v|\,|(Y-X)v|\leq d|v|^2.
\]
Hence
\[
 X-dI\leq Y\leq X+dI.
\]
By \eqref{eq:cf-order}, the nonnegativity of the weights
and the identity $\lambda_i(X+tI)=\lambda_i(X)+t$,
we obtain
\[
 \Ma(X)-dS=\Ma(X-dI)
 \leq\Ma(Y)
 \leq\Ma(X+dI)=\Ma(X)+dS.
\]
Therefore,
\[
 |\Ma(Y)-\Ma(X)|\leq S\opnorm{Y-X},
\]
which proves that $\Ma$ is globally Lipschitz continuous.
Moreover, if $F$ satisfies \eqref{eq:operator} with constant
weights, then $F(X)-F(0)=\Ma(X)$, by comparing $0$ and $X$
to a common scalar lower bound. Taking $F(0)=0$,
$S=\sum_i a_i$ and $k=a_1+a_n>0$ gives $F=\Ma$ and
$\aext=(a_1+a_n)/2$. In particular, the operator governing
our toy model \eqref{semplice} belongs to this class when
$a_1=a_n=1$, with all intermediate weights equal to zero,
and $k=S=2$.

The class 
$$
\mathcal{F}:=\bigcup_{0<k\leq S<\infty}\mathcal F_{k,S}
$$
contains every autonomous uniformly elliptic $F:\Sn\to\R$. 
Moreover, the class $\mathcal F$ also contains the truncated operators, obtained by
taking constant unit weights on the first or last $j$ eigenvalues and
zero weights elsewhere. In particular, $F(X)=\lambda_1(X)$ lies in
$\mathcal F_{1,1}$ with weights $(1,0,\ldots,0)$. For any rank-one
orthogonal projection matrix $P$ and any $t>0$, one has $F(tP)-F(0)=0$,
whereas $\operatorname{tr}(tP)=t$. Thus $F$ admits no positive lower
ellipticity constant, and the inclusion of the autonomous uniformly
elliptic operators in $\mathcal F$ is strict for every $n\geq2$.

To verify that autonomous uniformly elliptic operators
belong to $\mathcal F$, in the trace convention
\cite[\S~2.1, (2.2)]{FV}, let $0<\sigma_m\leq\sigma_M$
be given positive numbers. Let $F:\mathbb{S}^n\to\mathbb{R}$
be continuous and such that for every $(X,Y)\in\mathcal D$,
\[
 \sigma_m\operatorname{tr}(Y-X)\leq F(Y)-F(X)
 \leq\sigma_M\operatorname{tr}(Y-X).
\]
Since $\operatorname{tr}(Y-X)=\sum_i(\lambda_i(Y)-\lambda_i(X))>0$,
the choice
\[
 a_i(X,Y)=\frac{F(Y)-F(X)}{\operatorname{tr}(Y-X)}
 \qquad(i=1,\ldots,n)
\]
satisfies \eqref{eq:operator} with $a_i(X,Y)\in[\sigma_m,\sigma_M]$.
Thus $F\in\mathcal F_{2\sigma_m,n\sigma_M}$. In particular, this class
contains the Pucci operators
$$\mathcal{M}_{\sigma_m,\sigma_M}^+(X):=\sigma_m\sum_{\lambda_i(X)< 0}\lambda_i(X)+\sigma_M \sum_{\lambda_i(X)>0}\lambda_i(X),$$
$$
\mathcal{M}_{\sigma_m,\sigma_M}^-(X):=\sigma_M\sum_{\lambda_i(X)< 0}\lambda_i(X)+\sigma_m \sum_{\lambda_i(X)>0 }\lambda_i(X),$$
when $0<\sigma_m\leq\sigma_M$ are fixed positive numbers and $X\in\Sn$, \cite{CC}.

For our toy model \eqref{semplice}, we recall that,
for every symmetric $n\times n$ matrix $X\in\Sn$, $n\geq2$,
\begin{equation}\label{semplicegeneral}
\mathcal{M}^{-}_{\frac{1}{n-1},1}(X)\leq \lambda_1(X)+\lambda_n(X)\leq \mathcal{M}^{+}_{\frac{1}{n-1},1}(X).
\end{equation}
Consequently, every continuous viscosity solution of
\eqref{semplice} belongs to the class
$\mathcal S(1/(n-1),1,0)$ introduced in \cite{CC}.
The operator $\lambda_1+\lambda_n$ belongs to
$\mathcal F_{2,2}$ and is not uniformly elliptic for $n\geq3$.

We introduce the following definition of viscosity inequalities.

\begin{definition}[Viscosity inequalities]\label{definizione_viscosa}
Let $G\geq0$ be a nonnegative constant and let $F:\Sn\to\R$ be continuous and nondecreasing in the matrix order. Assume that \eqref{eq:H} holds. Let $u\in C(\Omega)$. We say that $u$
satisfies
\begin{equation}\label{eq:inequalities2}
 -G\leq F(D^2u)+H(Du)\leq G
\end{equation}
in the viscosity sense in $\Omega$ if, for every
$x\in\Omega$ and every $\phi\in C^2$ in a neighborhood
of $x$, the following conditions hold:
\begin{enumerate}[label=(\roman*)]
\item If $u-\phi$ has a local maximum at $x$, then
\[
 F(D^2\phi(x))+H(D\phi(x))\geq-G.
\]
\item If $u-\phi$ has a local minimum at $x$, then
\[
 F(D^2\phi(x))+H(D\phi(x))\leq G.
\]
\end{enumerate}
\end{definition}

\section{Key Lemma}
In this section, we present the key idea on which the proof of Theorem \ref{thm:main} is based.

The Theorem on Sums, see \cite[Theorem~3.2]{CIL},
yields in our setting a matrix inequality
with a particular block structure, from which
one immediately deduces $X\leq Y$.
However, even when $X\ne Y$, this matrix order alone
is not sufficient to obtain a strictly positive increment
of $F$ when some of the weights vanish.
The lemma shows that the additional block structure
provides quantitative lower bounds for the increments
of both extreme eigenvalues, allowing us to exploit
the condition $a_1(X,Y)+a_n(X,Y)\geq k>0$.

Given $T\in\mathbb S^n$, set
\[
 \mathcal B(T)=
 \begin{pmatrix}
 T&-T\\
 -T&T
 \end{pmatrix}.
\]

\begin{lemma}\label{lem:gap}
Let $n\geq2$, $b,h>0$, and suppose that $T,X,Y\in\Sn$ satisfy
\begin{equation}\label{eq:block}
 \diag(X,-Y)\leq\mathcal B(T),\qquad
 T\leq bI,\qquad
 \lambda_1(T)\leq-h.
\end{equation}
Then $X\leq Y$ and
\begin{equation}\label{eq:gaps}
 \begin{gathered}
 \lambda_1(Y)-\lambda_1(X)\geq\frac{h^2}{b+h},\\
 \lambda_n(Y)-\lambda_n(X)\geq\frac{h^2}{b+h}.
 \end{gathered}
\end{equation}
Consequently, for every $F\in\mathcal F_{k,S}$,
\begin{equation}\label{eq:operator-gap}
 F(Y)-F(X)\geq
 2\aext\frac{h^2}{b+h}.
\end{equation}
\end{lemma}

\begin{proof}

Evaluating the first inequality in \eqref{eq:block}
on vectors $(v,v)\in\R^{2n}$, we obtain
\[
 v^T(X-Y)v\leq0
 \qquad\text{for every }v\in\R^n.
\]
Hence $X\leq Y$.

Similarly, evaluating on $(v,0)$ and $(0,v)$ gives
\[
 X\leq T,\qquad -Y\leq T.
\]
By the Courant--Fischer monotonicity \eqref{eq:cf-order},
it follows that
\begin{equation}\label{eq:extreme-pre}
 \begin{gathered}
\lambda_1(X)
 \leq\lambda_1(T)\leq-h,\\
\lambda_n(Y)
 \geq-\lambda_1(T)\geq h.
 \end{gathered}
\end{equation}

Since $T\leq bI$, we also have
\[
 \mathcal B(bI)-\mathcal B(T)
 =\mathcal B(bI-T)\geq0.
\]
Combining this with \eqref{eq:block}, we obtain
\begin{equation}\label{eq:schur-matrix}
 \mathcal N:=
 \begin{pmatrix}
  bI-X & -bI\\
  -bI  & bI+Y
 \end{pmatrix}
 \geq0.
\end{equation}

We claim that both diagonal blocks of
$\mathcal N$ are positive definite.

Indeed, $\mathcal N\geq0$ implies
$bI-X\geq0$ and $bI+Y\geq0$.
Suppose that $(bI-X)v=0$ for some $v\in\R^n$.
Then
\[
 (v,0)^T\mathcal N(v,0)=0.
\]
For a positive semidefinite symmetric matrix,
$z^T\mathcal Nz=0$ implies $\mathcal Nz=0$.
Consequently,
\[
 \mathcal N
 \begin{pmatrix}v\\0\end{pmatrix}
 =
 \begin{pmatrix}0\\-bv\end{pmatrix}
 =0.
\]
Since $b>0$, necessarily $v=0$.
Thus $bI-X$ is positive definite.
The same argument, applied to vectors $(0,v)$,
shows that $bI+Y$ is positive definite.

Therefore,
\begin{equation}\label{eq:positive-blocks}
 bI-X>0,\qquad bI+Y>0.
\end{equation}

\smallskip

We now apply the Schur complement criterion
\cite[Theorem~1.12(b), \S~1.4, p.~34]{HornZhang}.
Recall that, for a symmetric block matrix
\[
 \mathcal H=
 \begin{pmatrix}
  A&C\\ C^T&D
 \end{pmatrix},
 \qquad A>0,
\]
the condition $\mathcal H\geq0$ is equivalent to
\[
 D-C^TA^{-1}C\geq0.
\]

Applying this criterion to \eqref{eq:schur-matrix},
with $A=bI-X$, yields
\[
 bI+Y-b^2(bI-X)^{-1}\geq0.
\]
Equivalently,
\begin{equation}\label{eq:schur-lower-Y}
 Y\geq b^2(bI-X)^{-1}-bI.
\end{equation}

Consider the scalar function
\[
 f_b(t)=\frac{b^2}{b-t}-b
       =\frac{bt}{b-t},
 \qquad t<b.
\]
Since
\[
 f_b'(t)=\frac{b^2}{(b-t)^2}>0,
\]
the function $f_b$ is strictly increasing
on $(-\infty,b)$.

By \eqref{eq:positive-blocks}, there exists $\eta>0$ such that
$X\leq(b-\eta)I$. Hence \eqref{eq:cf-order} gives
$\lambda_i(X)\leq b-\eta<b$ for every $i$.
The spectral theorem and the monotonicity
of $f_b$ therefore give
\[
 \lambda_i\bigl(
 b^2(bI-X)^{-1}-bI
 \bigr)
 =f_b(\lambda_i(X)),
 \qquad i=1,\ldots,n.
\]
Applying \eqref{eq:cf-order} to \eqref{eq:schur-lower-Y}
and taking the smallest eigenvalue, we conclude that
\[
 \lambda_1(Y)
 \geq f_b(\lambda_1(X))
 =\frac{b\lambda_1(X)}{b-\lambda_1(X)}.
\]
Consequently,
\begin{equation}\label{eq:first-gap-schur}
 \lambda_1(Y)-\lambda_1(X)
 \geq\frac{\lambda_1(X)^2}{b-\lambda_1(X)}.
\end{equation}

Now set $s=-\lambda_1(X)\geq h$, by
\eqref{eq:extreme-pre}.
The function
\[
 s\longmapsto\frac{s^2}{b+s}
\]
is increasing for $s\geq0$, since
\[
 \frac{d}{ds}\frac{s^2}{b+s}
 =\frac{s(2b+s)}{(b+s)^2}\geq0.
\]
Hence \eqref{eq:first-gap-schur} implies
\begin{equation}\label{eq:min-gap-schur}
 \lambda_1(Y)-\lambda_1(X)
 \geq\frac{s^2}{b+s}
 \geq\frac{h^2}{b+h}.
\end{equation}

The hypotheses of the lemma are invariant under
$(X,Y)\mapsto(-Y,-X)$, since $\mathcal B(T)$ is invariant
under exchange of the two block coordinates. Applying
the estimate for the smallest eigenvalue to $(-Y,-X)$ gives
\[
 \lambda_n(Y)-\lambda_n(X)
 =\lambda_1(-X)-\lambda_1(-Y)
 \geq \frac{h^2}{b+h}.
\]

Finally, since $X\leq Y$, \eqref{eq:cf-order} gives
\[
 \lambda_i(Y)-\lambda_i(X)\geq0,
 \qquad i=1,\ldots,n.
\]
The strictly positive extreme eigenvalue increments
imply $X\ne Y$. Using $a_i(X,Y)\geq0$ in
\eqref{eq:operator} and retaining the two extreme contributions, we obtain
\[
 \begin{aligned}
 F(Y)-F(X)
 &=\sum_{i=1}^n a_i(X,Y)
   \bigl(\lambda_i(Y)-\lambda_i(X)\bigr)\\
 &\geq\bigl(a_1(X,Y)+a_n(X,Y)\bigr)\frac{h^2}{b+h}\\
 &\geq k\frac{h^2}{b+h}=2\aext\frac{h^2}{b+h}.
 \end{aligned}
\]
This proves \eqref{eq:operator-gap} and
completes the proof.
\end{proof}

\section{Proof of the Lipschitz estimate}

Before proving our main result, Theorem~\ref{thm:main},
we recall its statement in a complete form.

\begin{mainrestatement}
Let $k,S$ be positive given numbers such that $0<k\leq S$.
Assume that $F\in\mathcal F_{k,S}$, so that there exist
weights $a_i(X,Y)$, $i=1,\dots,n$, as in \eqref{eq:operator},
and assume that \eqref{eq:H} holds. Suppose that $u\in C(\Omega)$
satisfies \eqref{eq:inequalities} in the viscosity sense in
$B_R(x_0)\Subset\Omega$.
Set $U=\osc_{B_R(x_0)}u$ and $\aext=k/2$.
Then
\begin{equation*}
 \Lip(u;B_{R/2}(x_0))
 \leq\frac{2048}{R}\left[
 \sqrt{\frac{U(SU+R^2G)}{\aext}}
       +\frac{C_H}{\aext}U(R+U)\right].
 \tag{\ref*{eq:sharp}}
\end{equation*}
\end{mainrestatement}

\medskip

\begin{proof}[Proof of Theorem~\ref{thm:main}]

We first establish the estimate in $B_1$, assuming that
\eqref{eq:inequalities} holds and
$\osc_{B_1}u\leq1$. Set
\begin{equation}\label{eq:parameter}
 \Lambda=\sqrt{\frac{S+G}{\aext}}+\frac{C_H}{\aext},
 \qquad K=1024\Lambda,\qquad \delta=\frac1K.
\end{equation}
Since $S\geq2\aext$, we have $\Lambda\geq\sqrt2$
and consequently $K>4$.

Consider the concave function
\begin{equation}\label{eq:profile}
 \varphi(r)=2Kr-\frac23(Kr)^{3/2},
 \qquad 0\leq r\leq\delta.
\end{equation}
For $0<r\leq\delta$, direct differentiation gives
\[
 \varphi'(r)=K(2-\sqrt{Kr}),\qquad
 \varphi''(r)=-\frac{K^{3/2}}{2\sqrt r}.
\]
Since $0<Kr\leq1$, it follows that
\[
 K\leq\varphi'(r)\leq2K,\qquad
 \varphi(0)=0,\qquad
 \varphi(\delta)=\frac43.
\]
In particular, $\varphi$ is increasing, nonnegative,
and $\varphi(r)\leq2Kr$.

Fix $z\in B_{1/2}$ and consider
\begin{equation}\label{eq:maximum}
 \begin{gathered}
 \Psi(x,y)=u(x)-u(y)-\varphi(|x-y|)
            -16|x-z|^2,\\
 (x,y)\in\Delta_z:=
 \left\{(x,y)\in\R^n\times\R^n:
 |x-z|\leq\frac14,\ |x-y|\leq\delta\right\}.
 \end{gathered}
\end{equation}
The set $\Delta_z$ is compact and contained in
$B_1\times B_1$. Indeed, for every $(x,y)\in\Delta_z$,
\[
 |x|\leq|x-z|+|z|<\frac34,
 \qquad
 |y|\leq|y-x|+|x|<\delta+\frac34<1.
\]

We claim that $\Psi\leq0$ on $\Delta_z$.
Suppose, by contradiction, that $\Psi$ attains
a positive maximum at $(\hat x,\hat y)\in\Delta_z$.
Since $\osc_{B_1}u\leq1$, if
$|\hat x-z|=1/4$, then
\[
 \Psi(\hat x,\hat y)
 \leq1-\varphi(|\hat x-\hat y|)-1\leq0.
\]
Similarly, if $|\hat x-\hat y|=\delta$, then
\[
 \Psi(\hat x,\hat y)
 \leq1-\varphi(\delta)
 =-\frac13<0.
\]
Finally, $\Psi(x,x)=-16|x-z|^2\leq0$.
Thus the positive maximum must occur at an
interior point away from the diagonal, namely
\[
 |\hat x-z|<\frac14,\qquad
 0<r:=|\hat x-\hat y|<\delta.
\]

Let
\[
 e=\frac{\hat x-\hat y}{r},
 \qquad P=e\otimes e,
 \qquad \Phi(x,y)=\varphi(|x-y|).
\]
The first derivatives of $\Phi$ at
$(\hat x,\hat y)$ are
\[
 D_x\Phi=\varphi'(r)e=:p,
 \qquad D_y\Phi=-p,
 \qquad K\leq|p|\leq2K.
\]
Moreover, the Hessian of the radial function
$\varphi(|\cdot|)$ at $\hat x-\hat y$ is
\begin{equation}\label{eq:curvature}
 \begin{gathered}
 A=\alpha P+\beta(I-P),\\
 \alpha=\varphi''(r)
       =-\frac{K^{3/2}}{2\sqrt r},
 \qquad
 \beta=\frac{\varphi'(r)}r
   =\frac{K(2-\sqrt{Kr})}{r}.
 \end{gathered}
\end{equation}
In particular, $A$ has the radial eigenvalue
$\alpha<0$ and the tangential eigenvalue $\beta>0$
with multiplicity $n-1$.

The choice of the profile gives two useful
relations. Indeed,
\[
 \frac{\alpha}{\beta}
 =-\frac{\sqrt{Kr}}{2(2-\sqrt{Kr})},
 \qquad
 \frac{\alpha^2}{\beta}
 =\frac{K^2}{4(2-\sqrt{Kr})}.
\]
Since $0<Kr<1$, we obtain
\begin{equation}\label{eq:profile-estimates}
 -\frac{\beta}{2}\leq\alpha<0,
 \qquad
 \frac{\alpha^2}{\beta}\geq\frac{K^2}{8}.
\end{equation}

We now apply the theorem of sums
\cite[Theorem~3.2]{CIL}. To this end, write
\[
 \Psi(x,y)=u_1(x)+u_2(y)-\Phi(x,y),
\]
where
\[
 u_1(x)=u(x)-16|x-z|^2,
 \qquad u_2(y)=-u(y).
\]
Both functions are upper semicontinuous, and
$(\hat x,\hat y)$ is an interior local maximum point
of $\Psi$ at which $\Phi$ is of class $C^2$.

The full Hessian of $\Phi$ has the block structure
\[
 D^2\Phi(\hat x,\hat y)
 =\begin{pmatrix}A&-A\\-A&A\end{pmatrix}
 =\mathcal B(A),
\]
and direct matrix multiplication gives
\[
 \bigl(D^2\Phi(\hat x,\hat y)\bigr)^2
 =2\begin{pmatrix}A^2&-A^2\\-A^2&A^2\end{pmatrix}
 =2\mathcal B(A^2).
\]
The theorem of sums provides, for every
$\varepsilon>0$, symmetric matrices $X,Z\in\Sn$
such that
\[
 (p,X)\in\overline J^{2,+}u_1(\hat x),
 \qquad
 (-p,Z)\in\overline J^{2,+}u_2(\hat y),
\]
and
\[
 \diag(X,Z)
 \leq\mathcal B(A)+2\varepsilon\mathcal B(A^2).
\]
Choosing $\varepsilon=1/(2\beta)>0$ and setting
$Y=-Z$, we obtain
\begin{equation}\label{eq:sums}
 \diag(X,-Y)\leq\mathcal B(\Theta),
 \qquad
 \Theta=A+\frac{A^2}{\beta}.
\end{equation}

Let $q=32(\hat x-z)$. Since
\[
 D(16|x-z|^2)=32(x-z),
 \qquad
 D^2(16|x-z|^2)=32I,
\]
adding back the localization term to the
first superjet and changing signs in the
second superjet yields
\begin{equation}\label{eq:jets}
 \begin{gathered}
 (p+q,X+32I)\in
     \overline J^{2,+}u(\hat x),\\
 (p,Y)\in\overline J^{2,-}u(\hat y),\\
 |p|\leq2K,\qquad |q|<8.
 \end{gathered}
\end{equation}
The same transformations hold for closed
semijets by continuity of the derivatives of
the localization term.

We can now use the viscosity inequalities.
Since the operator and the Hamiltonian are
continuous, the inequalities extend to the
closed semijets, see
\cite[Remark~2.4]{CIL}. Consequently,
\[
 \begin{aligned}
 F(X+32I)+H(p+q)&\geq-G,\\
 F(Y)+H(p)&\leq G.
 \end{aligned}
\]
By \eqref{eq:identities} with $t=32$,
\[
 F(X+32I)-F(X)=32\sum_{i=1}^n a_i(X,X+32I)\leq32S.
\]
We obtain
\begin{equation}\label{eq:viscosity}
 \begin{gathered}
 F(X)+32S+H(p+q)\geq-G,\\
 F(Y)+H(p)\leq G.
 \end{gathered}
\end{equation}
Subtracting these inequalities gives
\[
 F(Y)-F(X)
 \leq32S+2G+H(p+q)-H(p).
\]
By \eqref{eq:H} and \eqref{eq:jets},
\[
 \begin{aligned}
 |H(p+q)-H(p)|
 &\leq C_H(1+|p|+|q|)|q|\\
 &\leq8C_H(1+2K+8)\\
 &=C_H(72+16K).
 \end{aligned}
\]
We have therefore established the upper bound
\begin{equation}\label{eq:upper}
 F(Y)-F(X)
 \leq32S+2G+C_H(72+16K).
\end{equation}

We next derive a lower bound for the same
difference. To this end, we first examine
the spectrum of $\Theta$.

Since $A=\alpha P+\beta(I-P)$ and $P$ is an
orthogonal projection, we have
\[
 A^2=\alpha^2P+\beta^2(I-P),
\]
and therefore
\[
 \Theta=
 \left(\alpha+\frac{\alpha^2}{\beta}\right)P
 +2\beta(I-P).
\]
Its radial eigenvalue is
\[
 \theta=\alpha+\frac{\alpha^2}{\beta}
       =\alpha\left(1+\frac{\alpha}{\beta}\right),
\]
while the remaining $n-1$ eigenvalues are
equal to $2\beta$. Since
$-1/2\leq\alpha/\beta<0$, it follows that
\[
 \alpha\leq\theta\leq\frac{\alpha}{2}<0.
\]
Thus
\begin{equation}\label{eq:theta-bounds}
 \Theta\leq2\beta I,\qquad
 \lambda_1(\Theta)=\theta
 \leq-\frac{|\alpha|}{2}.
\end{equation}

Notice that \eqref{eq:sums} also implies
$X\leq Y$.
We now exploit Lemma~\ref{lem:gap}.

Indeed, \eqref{eq:sums} and
\eqref{eq:theta-bounds} verify the
hypotheses of that lemma with
\[
 b=2\beta,\qquad h=\frac{|\alpha|}{2}.
\]
Using the weights of this ordered pair, we consequently obtain
\[
 F(Y)-F(X)\geq\bigl(a_1(X,Y)+a_n(X,Y)\bigr)\frac{h^2}{2\beta+h}
 \geq2\aext\frac{h^2}{2\beta+h}.
\]
Now $|\alpha|\leq\beta/2$ by
\eqref{eq:profile-estimates}, so
$h\leq\beta/4$ and
\[
 2\beta+h\leq\frac94\beta\leq3\beta.
\]
Consequently,
\[
 \frac{2h^2}{2\beta+h}
 =\frac{\alpha^2/2}{2\beta+|\alpha|/2}
 \geq\frac{\alpha^2}{6\beta}.
\]
Using again \eqref{eq:profile-estimates},
we conclude that
\begin{equation}\label{eq:lower}
 F(Y)-F(X)
 \geq\aext\frac{\alpha^2}{6\beta}
 \geq\aext\frac{K^2}{48}.
\end{equation}

Combining \eqref{eq:upper} and
\eqref{eq:lower}, we find
\[
 \frac{K^2}{48}
 \leq\frac{32S+2G}{\aext}
   +\frac{C_H}{\aext}(72+16K).
\]
By the definition of $\Lambda$,
\[
 \frac{S+G}{\aext}\leq\Lambda^2,
 \qquad
 \frac{C_H}{\aext}\leq\Lambda.
\]
Moreover, $\Lambda\geq\sqrt2>1$.
It follows that
\[
 \begin{aligned}
 \frac{K^2}{48}
 &\leq32\Lambda^2+
       72\Lambda+16\Lambda K\\
 &\leq104\Lambda^2+16\Lambda K.
 \end{aligned}
\]
Since $K=1024\Lambda$, we have
$104\Lambda^2\leq\Lambda K$.
Therefore
\begin{equation}\label{eq:contradiction}
 \frac{K^2}{48}\leq17\Lambda K,
\end{equation}
which implies $K\leq816\Lambda$,
contradicting the choice $K=1024\Lambda$.

Thus the assumed positive maximum cannot
exist, and
\[
 \Psi(x,y)\leq0
 \qquad\text{for every }(x,y)\in\Delta_z
\]
and every $z\in B_{1/2}$.

Taking $x=z$ and $y\in B_{1/2}$ with
$|z-y|\leq\delta$, we obtain
\[
 u(z)-u(y)
 \leq\varphi(|z-y|)
 \leq2K|z-y|.
\]
Exchanging $z$ and $y$ gives the reverse
inequality, hence
\[
 |u(z)-u(y)|\leq2K|z-y|
 \qquad\text{if }|z-y|\leq\delta.
\]
For $|z-y|>\delta=1/K$, the oscillation
bound gives
\[
 |u(z)-u(y)|\leq1
 <K|z-y|\leq2K|z-y|.
\]
Therefore
\begin{equation}\label{eq:normalized}
 \Lip(u;B_{1/2})
 \leq2K
 =2048\left(
 \sqrt{\frac{S+G}{\aext}}+\frac{C_H}{\aext}
 \right).
\end{equation}

We finally return to the original ball
$B_R(x_0)$. Let
$U=\osc_{B_R(x_0)}u$.
If $U=0$, then $u$ is constant on the ball
and the conclusion is immediate.
We may therefore assume $0<U<\infty$
and define
\[
 v(\xi)=
 \frac{u(x_0+R\xi)-\inf_{B_R(x_0)}u}{U},
 \qquad \xi\in B_1.
\]
Then $\osc_{B_1}v=1$. Set $\rho=U/R^2$ and
$\widetilde F(M)=\rho^{-1}F(\rho M)$. Its weights are
$\widetilde a_i(X,Y)=a_i(\rho X,\rho Y)$, since
$\lambda_i(\rho M)=\rho\lambda_i(M)$. Their endpoint sum is at least
$k$, and their sum on $(X,X+tI)$ is at most $S$ because
$\rho(X+tI)=\rho X+\rho tI$. Thus $\widetilde F\in\mathcal F_{k,S}$.
The rescaled function satisfies the viscosity inequalities for
$\widetilde F$ with
\begin{equation}\label{eq:scaling}
 \widetilde G=\frac{R^2G}{U},
 \qquad
 \widetilde H(p)=
 \frac{R^2}{U}H\left(\frac URp\right).
\end{equation}
Indeed, an upper or lower $C^2$ test
for $v$ induces the corresponding test
for $u$ through the change of variables
$x=x_0+R\xi$, with first and second
derivatives multiplied by $U/R$
and $U/R^2$, respectively.

Furthermore, for every $p,q\in\R^n$,
assumption \eqref{eq:H} implies
\[
 \begin{aligned}
 |\widetilde H(p+q)-\widetilde H(p)|
 &\leq C_H(R+U|p|+U|q|)|q|\\
 &\leq C_H(R+U)(1+|p|+|q|)|q|.
 \end{aligned}
\]
Thus the normalized estimate
\eqref{eq:normalized} applies to $v$
with forcing bound $R^2G/U$ and
Hamiltonian increment constant
$C_H(R+U)$. We obtain
\[
 \Lip(v;B_{1/2})
 \leq2048\left[
 \sqrt{\frac{S+R^2G/U}{\aext}}
 +\frac{C_H(R+U)}{\aext}
 \right].
\]
Since
\[
 \Lip(u;B_{R/2}(x_0))
 =\frac UR\Lip(v;B_{1/2}),
\]
multiplying the previous estimate
by $U/R$ yields
\[
 \Lip(u;B_{R/2}(x_0))
 \leq\frac{2048}{R}
 \left[
 \sqrt{\frac{U(SU+R^2G)}{\aext}}
 +\frac{C_H}{\aext}U(R+U)
 \right].
\]
This proves \eqref{eq:sharp}.
\end{proof}

\subsection{Criterion for weighted traces}
\leavevmode\par\nobreak
\vspace{0.4cm}
\noindent
In this last part, we present a direct and fundamental
consequence of our work.

\begin{corollary}[Criterion for weighted partial traces]
\label{cor:sharp-criterion}
Let $n\geq2$ and $\mathbf a\in[0,\infty)^n$.
The following statements are equivalent.
\begin{enumerate}[label=(\roman*)]
\item $a_1+a_n>0$.
\item For every open set $\Omega\subset\R^n$, every continuous
viscosity solution of
\[
 \Ma(D^2u)=0 \qquad\text{in }\Omega
\]
is locally Lipschitz in $\Omega$.
\end{enumerate}
\end{corollary}

\begin{proof}
If $a_1+a_n>0$, Theorem~\ref{thm:main} with $H\equiv0$ and
$G=C_H=0$ gives, for every $B_R\Subset\Omega$,
\[
 \Lip(u;B_{R/2})
 \leq \frac{2048}{R}
 \sqrt{\frac{2\sum_{i=1}^n a_i}{a_1+a_n}}\,
 \osc_{B_R}u.
\]
Conversely, suppose that $a_1=a_n=0$. If $n\geq3$, the
counterexample in \cite[Section~2.1]{FG}
shows that (ii) fails for every choice of the intermediate
weights. If $n=2$, then $\Ma\equiv0$ and every continuous
function is a viscosity solution, including functions
that are not locally Lipschitz.
\end{proof}

\appendix
\section{The endpoint counterexample}\label{app:endpoint-counterexample}

\begin{proof}[Proof of the counterexample]
In dimension three, consider
\[
 F(X)=\lambda_2(X),\qquad
 u(x)=\sqrt{|x_1|},\qquad
 P=\{x\in\R^3:x_1=0\}.
\]

\smallskip

The weights $(0,1,0)$ give \eqref{eq:operator}, and
$F(X+tI)-F(X)=t$ for $t>0$, so the scalar-shift bound holds with
$S=1$. The operator is continuous, since for $d=\opnorm{Y-X}$,
\[
 X-dI\leq Y\leq X+dI
 \quad\Longrightarrow\quad
 \lambda_2(X)-d\leq\lambda_2(Y)\leq\lambda_2(X)+d
\]
by \eqref{eq:cf-order}.

To see why no choice of weights can give a positive endpoint bound, take
\[
 X=\diag(-1,0,0),\qquad Y=\diag(0,0,1).
\]
Then $X\leq Y$ and the three ordered eigenvalue increments are
$(1,0,1)$. Hence every representation in \eqref{eq:operator} gives
\[
 0=\lambda_2(Y)-\lambda_2(X)=a_1(X,Y)+a_3(X,Y).
\]

The function $u$ is obviously continuous.

\medskip
Fix $p\in P.$ 
For $x_1\ne0$ the middle eigenvalue is zero, hence $\lambda_2(D^2u)=0$
classically on $\R^3\setminus P$.
If $\phi$ is a $C^2$ function touching $u$ from above at $p$, then it would satisfy
\[
 \frac{1}{\sqrt t}
 \leq\frac{\phi(p+te_1)-\phi(p)}{t}
 \longrightarrow\partial_1\phi(p)\in\R
 \qquad(t\downarrow0).
\]
Hence, there is no smooth function touching $u$ from above
at that point.

Now let $\phi\in C^2$ touch $u$ from below at $p$. We must show that
$\lambda_2(A)\leq0$, where $A=D^2\phi(p)$. For every $v\in P$,
the line $p+tv$ lies in $P$, so for all sufficiently small $|t|$,
\[
 \phi(p+tv)\leq u(p+tv)=0=\phi(p).
\]
Thus $t\mapsto\phi(p+tv)$ has a local maximum at $t=0$, and
\[
 v^TAv=\left.\frac{d^2}{dt^2}\phi(p+tv)\right|_{t=0}\leq0
 \qquad(v\in P).
\]

Suppose that $\lambda_2(A)>0$. Then $\lambda_3(A)\geq\lambda_2(A)>0$.
The corresponding orthonormal eigenvectors span a plane $E$ on which
$v^TAv>0$ for every nonzero $v$. Since $E$ and $P$ are both planes
in $\R^3$, Grassmann's formula gives
\[
 \dim(E\cap P)=2+2-\dim(E+P)\geq 2+2-3=1.
\]
Choose $0\ne v\in E\cap P$. Since $v\in E$, we have $v^TAv>0$;
since $v\in P$, we have $v^TAv\leq0$. This contradiction proves
$\lambda_2(A)\leq0$, as required for a test from below.

Therefore $u$ solves $\lambda_2(D^2u)=0$ in the viscosity sense
throughout $\R^3$.
Moreover, for every $p\in P$,
\[
 \frac{|u(p+te_1)-u(p)|}{t}
 =\frac{1}{\sqrt t}\longrightarrow+\infty
 \qquad(t\downarrow0).
\]
Thus $u$ is not locally Lipschitz at any point of $P$.
\end{proof}

\medskip
\noindent\textbf{Use of artificial intelligence.}
OpenAI's ChatGPT was used to assist with drafting and revising
parts of the manuscript, checking mathematical arguments and
references, and preparing the \LaTeX{} source.

\Addresses

\end{document}